\documentclass[authorcolumns,numberwithinsect,a4paper]{no-lipics}
\usepackage{cleveref}

\title{Color-Constrained Paths in Multipartite Tournaments of Independence Number Two}
\titlerunning{Color-Constrained Paths in Multipartite Tournaments of Independence Number Two}
\author{Julian Christoph Brinkmann}{Goethe University Frankfurt, Germany}{J.Brinkmann@em.uni-frankfurt.de}{https://orcid.org/0009-0000-0332-4543}{}
\authorrunning{J. C. Brinkmann}

\newcommand{\NP}{\mathsf{NP}}
\newcommand{\trSAT}{\mathsf{3\text{-}SAT}}
\newcommand{\RCP}{\mathsf{CCP}}
\newcommand{\Oh}{\mathcal{O}}

\begin{document}
\pagenumbering{roman}
\maketitle
\begin{abstract}
	A semicomplete multipartite digraph is a simple directed graph whose vertex set is partitioned into color classes such that two vertices are connected by at least one arc if and only if they belong to different color classes.
	A quasi-Hamiltonian path is a path containing at least one vertex from each color class.
	Bang-Jensen, Maddaloni and Simonsen (Discrete Appl. Math. 2013) proved that deciding whether such a path with prescribed start and end vertices exists is NP-complete.
	We prove that the problem remains NP-complete on multipartite tournaments in which every color class has size two.
	The same holds if the path must intersect each color class exactly once, or if it may intersect each color class at most once.
\end{abstract}

\thispagestyle{plain}
\tableofcontents
\clearpage
\pagenumbering{arabic}

\section{Introduction}
A \emph{semicomplete multipartite digraph} is a simple directed graph whose vertices are partitioned into \emph{color classes}, or \emph{parts}, such that two vertices are adjacent if and only if they belong to different color classes.
Both arcs may be present.
A \emph{multipartite tournament} is a semicomplete multipartite digraph without opposing arcs.
The color classes are precisely the maximal independent sets, so the independence number \(\alpha(D)\) of the underlying graph equals the maximum color class size.

All paths are directed and have no repeated vertices.
An \((s,t)\)-path starts at \(s\) and ends at \(t\), where \(s\) and \(t\) are distinct vertices.
A path is \emph{quasi-Hamiltonian} if it intersects every color class at least once.
If \(\alpha(D)=1\), then \(D\) is called a semicomplete digraph and every quasi-Hamiltonian path is a Hamiltonian path.
In this case, the Hamiltonian \((s,t)\)-path problem can be solved in polynomial time using the algorithm of Bang-Jensen, Manoussakis and Thomassen~\cite{DBLP:journals/jal/Bang-JensenMT92}.
For semicomplete multipartite digraphs, Bang-Jensen, Maddaloni and Simonsen~\cite{DBLP:journals/dam/Bang-JensenMS13} gave a polynomial-time algorithm for deciding whether there is a quasi-Hamiltonian path with endpoint set \(\{s,t\}\) and proved \(\NP\)-completeness when the order is prescribed.
Their reduction groups the literal occurrences of each clause into one color class.
Applied to \(\trSAT\), it yields independence number three, leaving the case of independence number two open~\cite{DBLP:journals/dam/Brinkmann26}.

Following Brinkmann~\cite{DBLP:journals/dam/Brinkmann26}, fix integers \(0\leq a\leq b\leq\alpha\) with \(b\geq1\).
The \emph{color-constrained path problem} \((a,b,\alpha)\text{-}\RCP\) asks whether a given semicomplete multipartite digraph \(D\) with every color class of size exactly \(\alpha\) and prescribed vertices \(s\ne t\) contains an \((s,t)\)-path \(P\) satisfying \(a\leq |V(P)\cap C|\leq b\) for every color class \(C\).
For \(\alpha=2\), the classification in~\cite{DBLP:journals/dam/Brinkmann26} leaves all cases except \((0,2,2)\text{-}\RCP\) open.
The latter problem is simply reachability from \(s\) to \(t\).
We settle three of the four remaining cases for \(\alpha=2\).

\begin{theoremq}\label{thm:main}
	The problems \((0,1,2)\text{-}\RCP\), \((1,1,2)\text{-}\RCP\) and \((1,2,2)\text{-}\RCP\) are \(\NP\)-complete even on multipartite tournaments.
\end{theoremq}

In particular, deciding whether a multipartite tournament of independence number two contains a quasi-Hamiltonian \((s,t)\)-path is \(\NP\)-complete.
Together with the classification in~\cite{DBLP:journals/dam/Brinkmann26}, this leaves only the problems \((\alpha,\alpha,\alpha)\text{-}\RCP\) for \(\alpha\geq2\) unclassified.
The problem \((\alpha,\alpha,\alpha)\text{-}\RCP\) is the Hamiltonian \((s,t)\)-path problem restricted to semicomplete multipartite digraphs with uniform color class size \(\alpha\).
The complexity of the Hamiltonian \((s,t)\)-path problem in semicomplete multipartite digraphs is a long-standing open question.

\section{Common construction}\label{sec:reduction}
We reduce from \(\trSAT\).
Let \(\varphi=C_1\land\cdots\land C_m\) have variables \(x_1,\dots,x_n\), where \(m\geq1\) and unused variables have been discarded.
Let \(C_j=(\ell_{j,1}\lor\ell_{j,2}\lor\ell_{j,3})\).
We distinguish the three literal occurrences in \(C_j\) even if some of the literals are identical.
We use disjoint blocks \(B_1,\dots,B_{n+m}\) in the order
\begin{equation*}
	W_1,\dots,W_n,H_1,\dots,H_m,
\end{equation*}
one per variable, followed by one per clause.
Each block has an entry \(q\) and an exit \(r\), denoted by \(q_i,r_i\) in \(B_i\).
A \emph{traversal} is a \((q,r)\)-path within a block.
Set \(s=q_1\) and \(t=r_{n+m}\).

We call \(W_i\) the variable gadget for \(x_i\) and \(H_j\) the clause gadget for \(C_j\).
The gadgets for \((0,1,2)\text{-}\RCP\) differ from those for the other two problems, though their function is similar.
In both constructions, the traversals of the variable gadgets along a feasible path determine a truth assignment.
Each clause gadget \(H_j\) has three special vertices \(p_1,p_2,p_3\), called ports.
The port \(p_k\) corresponds to the \(k\)-th literal in \(C_j\) and is denoted globally by \(p_{j,k}\).
Each port forms a color class of size two with a vertex in the gadget for the variable underlying its literal.
We call the two vertices of a color class of size two \emph{mates}.
The pairing ensures that each clause traversal along a feasible path certifies at least one true literal in the associated clause under the extracted assignment.
All vertices without a specified mate initially form singleton color classes.
A later padding step ensures that all color classes have size exactly two.

We write \(A\to B\) if every vertex in \(A\) has an arc to every vertex in \(B\), omitting braces for singletons.
Between blocks, we add the bridges \(r_i\to q_{i+1}\) for \(1\leq i<n+m\).
For every other pair of vertices in different blocks and different color classes, we direct the arc from the later block to the earlier one.

\begin{lemma}\label{lem:order}
	Every \((s,t)\)-path consists of one traversal of each block in order, joined by the bridges.
	Conversely, any such choice of traversals gives an \((s,t)\)-path.
\end{lemma}
\begin{proof}
	For \(1\leq i<n+m\), the only arc leaving the union of the first \(i\) blocks is \(r_iq_{i+1}\).
	Every \((s,t)\)-path must use this bridge.
	If the path returned to this union, it would have to repeat the bridge to reach \(t\), which is impossible.
	The converse follows from the disjointness of the blocks.
\end{proof}

\section{Paths intersecting every color class}\label{sec:cover}
For both problems in which the path must intersect every color class, we create a vertex \(v_{j,k}\) for each literal occurrence \(\ell_{j,k}\) and make it the mate of \(p_{j,k}\).
These are the only color classes of size two before padding.
Given a satisfying assignment, we will visit exactly the vertices \(v_{j,k}\) corresponding to true literals and exactly the ports corresponding to false literals.

\subsection{The variable gadget}
\begin{figure}[!t]
	\centering
	\includegraphics{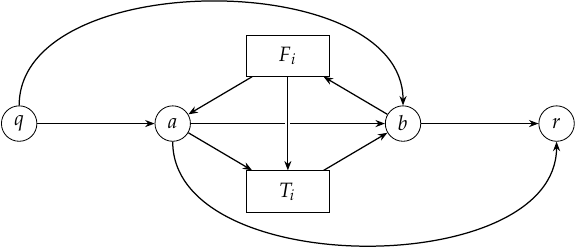}
	\caption{The variable gadget \(W_i\) with all arcs entering \(q\) or leaving \(r\) omitted for visual clarity.
		Each rectangle represents a transitive tournament.
		An arc incident with a rectangle represents all arcs in the indicated direction.}
	\label{fig:variable}
\end{figure}

For a variable \(x_i\), let \(T_i\) and \(F_i\) be the sets of vertices corresponding to occurrences of \(x_i\) and \(\neg x_i\), respectively.
The variable gadget \(W_i\) is the W-gadget from~\cite[Theorem~3.1]{DBLP:journals/dam/Bang-JensenMS13}.
Brinkmann~\cite{DBLP:journals/dam/Brinkmann26} also used this gadget for color-constrained paths.
The W-gadget is depicted in \cref{fig:variable}.
It consists of \(F_i\cup T_i\) and four additional vertices \(q,a,b,r\).
Within each of \(F_i\) and \(T_i\), we orient the arcs from the lexicographically smaller to the lexicographically larger index pair \((j,k)\).
The remaining arcs are given by
\begin{equation*}
	\begin{aligned}
		q&\to\{a,b\}\to r, & a&\to b, & r&\to q,\\
		r&\to F_i\cup T_i\to q, & a&\to T_i\to b, & b&\to F_i\to a, & F_i&\to T_i.
	\end{aligned}
\end{equation*}

\begin{lemma}\label{lem:variable}
	Every \((q,r)\)-path in \(W_i\) is disjoint from at least one of the sets \(F_i\) and \(T_i\).
	For each \(S\in\{F_i,T_i\}\), there is a \((q,r)\)-path in \(W_i\) with vertex set \(\{q,a,b,r\}\cup S\).
\end{lemma}
\begin{proof}
	Let \(P\) be a \((q,r)\)-path intersecting \(T_i\).
	As \(q\) is the start vertex of \(P\), every arc of \(P\) leaving \(T_i\) ends in \(b\).
	Thus, the vertices of \(T_i\) on \(P\) occur consecutively and are followed by \(b\).
	In particular, \(b\) cannot precede any vertex of \(T_i\) on \(P\).
	The first vertex of \(F_i\cup T_i\) on \(P\) cannot belong to \(F_i\), since its predecessor would then have to be \(b\).
	It therefore belongs to \(T_i\) and has predecessor \(a\).
	If \(P\) also intersects \(F_i\), then the successor of the last vertex of \(F_i\) on \(P\) belongs to \(\{q,a\}\cup T_i\).
	Both \(q\) and \(a\) have already occurred on \(P\), and returning to \(T_i\) would require a second visit to \(b\).
	This proves the first assertion.
	
	For the second assertion, use the traversal \(qabr\) if \(S=\emptyset\).
	Otherwise, list the vertices of \(S\) in lexicographic order of their index pairs.
	Use \(qbF_iar\) for \(S=F_i\) and \(qaT_ibr\) for \(S=T_i\), where each set denotes its ordered list.
\end{proof}

We only included the proof of~\cref{lem:variable}, which follows~\cite[Proof of Theorem~3.1]{DBLP:journals/dam/Bang-JensenMS13}, to keep this note self-contained.
\Cref{lem:variable} allows modeling truth assignments by associating the set \(F_i\) with setting \(x_i\) to false and associating \(T_i\) with setting \(x_i\) to true.
A traversal such as \(qabr\) may avoid both \(F_i\) and \(T_i\).
In this case either truth value is consistent with the visited occurrences, and we choose false when extracting an assignment.

\subsection{The clause gadget}
\begin{figure}[!t]
	\centering
	\includegraphics{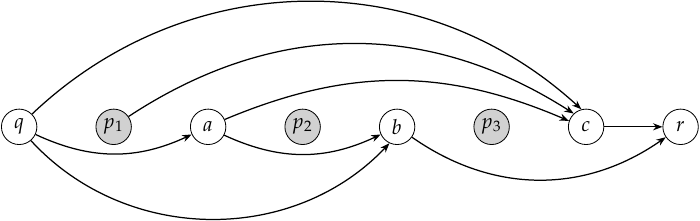}
	\caption{The clause gadget \(H_j\) with the ports \(p_1,p_2,p_3\) shaded.
		Exactly those arcs directed from left to right are drawn.
		All omitted arcs are directed from right to left.}
	\label{fig:clause}
\end{figure}

For each clause \(C_j\), introduce a tournament \(H_j\) with start vertex \(q\), end vertex \(r\), three \emph{ports} \(p_1,p_2,p_3\) and three additional vertices \(a,b,c\).
We order the vertices of \(H_j\) as \(q,p_1,a,p_2,b,p_3,c,r\).
With respect to this ordering, the arcs directed from left to right are precisely
\begin{align*}
	\{q,p_1,a\}\to c\to r && q\to a\to b\to r && q\to b.
\end{align*}
All other arcs are directed from right to left.
The gadget is visualized in~\cref{fig:clause}.

\begin{figure}[!t]
	\centering
	\includegraphics{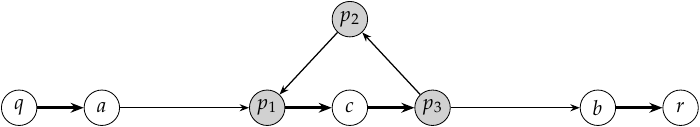}
	\caption{Visiting all three ports forces the thick subpaths.
		Thin arcs are possible joins.}
	\label{fig:forced}
\end{figure}

\begin{lemma}\label{lem:clause}
	For every proper subset of the ports, there is a traversal of \(H_j\) visiting precisely those ports and all non-port vertices.
	No traversal visits all three ports, even if it omits other vertices.
\end{lemma}
\begin{proof}
	The following traversals realize the seven proper subsets, grouped by the number of ports visited.
	\begin{equation*}
		\begin{array}{c@{\qquad}lll}
			0 & qacbr\\
			1 & qabp_1cr & qcp_2abr & qacp_3br\\
			2 & qcp_3p_2abr & qap_1cp_3br & qabp_2p_1cr
		\end{array}
	\end{equation*}
	Suppose that a traversal \(P\) contains all three ports.
	The only out-neighbors of \(p_1\) are \(q,c\), and the only in-neighbors of \(p_3\) are \(r,c\).
	Thus, \(p_1cp_3\) is a subpath of \(P\).
	Only \(b\) and \(c\) have arcs to \(r\), so \(b\) immediately precedes \(r\).
	Of the out-neighbors \(a,b,c\) of \(q\), only \(a\) is still available at this point.
	The three forced segments of \(P\) are shown in~\cref{fig:forced}.
	The remaining vertex \(p_2\) would have to lie between \(a\) and \(p_1\) or between \(p_3\) and \(b\).
	The first placement is impossible because \(p_2\to a\), and the second is impossible because \(b\to p_2\).
\end{proof}

\subsection{Correctness}
Given a satisfying assignment, use \cref{lem:variable} with \(T_i\) if \(x_i\) is true and \(F_i\) otherwise.
The chosen traversals visit exactly the vertices \(v_{j,k}\) of true literal occurrences.
In each clause the positions of false literals form a proper subset of the three positions.
By \cref{lem:clause}, we can visit exactly the corresponding ports and all non-port vertices of the clause gadget.
The path obtained by \cref{lem:order} visits every singleton and exactly one of \(v_{j,k}\) and \(p_{j,k}\) for each position \((j,k)\).

Conversely, suppose an \((s,t)\)-path \(P\) intersects every color class, possibly twice.
By \cref{lem:order,lem:variable}, setting \(x_i\) to false precisely when \(P\) has empty intersection with \(T_i\) makes every visited occurrence true.
Indeed, a visit to \(F_i\) excludes a visit to \(T_i\).
Each clause traversal misses a port by \cref{lem:clause}.
Its mate must lie on \(P\), so the clause has a true literal.
Thus, \(\varphi\) is satisfiable.
This proves both equivalences on the same graph.

\section{Paths intersecting each color class at most once}\label{sec:optional}
For \((0,1,2)\text{-}\RCP\), a missed port need not have a visited mate.
In fact, the traversals \(qabr\) in every variable gadget and \(qbacr\) in every clause gadget avoid all the pairs of \cref{sec:cover}.
We keep the block order and bridges but reverse the role of the ports.
Each clause now forces a visit to a port.
We will extract an assignment under which the mate of every port corresponding to a false literal lies on the path.

\subsection{The variable gadget}
Let \(d\geq1\) be the total number of occurrences of \(x_i\) and \(\neg x_i\).
List the negative occurrences first and the positive occurrences second, ordering each group lexicographically by position \((j,k)\).
Between \(q\) and \(r\) place layers in the order
\begin{equation*}
	X_1,G_1,X_2,\dots,G_{d-1},X_d\qquad\text{(only }X_1\text{ if }d=1\text{).}
\end{equation*}
Let \(X_h=\{u_h^T,u_h^F\}\) for \(1\leq h\leq d\) and \(G_h=\{g_h^T,g_h^F\}\) for \(1\leq h<d\).
The two vertices of each \(G_h\) are mates.
Within \(X_h\), put \(u_h^T\to u_h^F\).
If the \(h\)-th occurrence is at position \((j,k)\), pair \(p_{j,k}\) with \(u_h^F\) for \(x_i\) and with \(u_h^T\) for \(\neg x_i\).
The other vertex of \(X_h\) forms a singleton color class.

\begin{figure}[!t]
	\centering
	\includegraphics{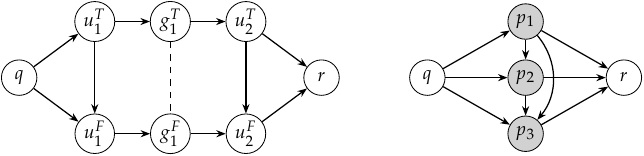}
	\caption{The variable gadget for two occurrences (left) and the clause gadget (right) for \((0,1,2)\text{-}\RCP\).
		The dashed line joins mates.
		Omitted arcs in either digraph are directed from right to left.
		The ports are shaded.}
	\label{fig:gadgets}
\end{figure}

The first and last layers are \(\{q\}\) and \(\{r\}\), respectively.
The only forward arcs are \({q\to X_1}\), \({X_d\to r}\) and
\begin{equation*}
	u_h^\sigma\to g_h^\sigma\to u_{h+1}^\sigma
		\qquad 1\leq h<d,\ \sigma\in\{T,F\}.
\end{equation*}
Direct every other arc between layers backwards.
The gadget is visualized in~\cref{fig:gadgets}.

\begin{lemma}\label{lem:tracks}
	Let \(P\) be a traversal of \(W_i\) intersecting each color class at most once.
	Then at least one of the following conditions holds.
	\begin{enumerate}
		\item For every negative occurrence \(h\), the path \(P\) visits \(u_h^T\).
		\item For every positive occurrence \(h\), the path \(P\) visits \(u_h^F\).
	\end{enumerate}
	For each \(\sigma\in\{T,F\}\), following the \(\sigma\)-track from \(q\) to \(r\) gives a traversal intersecting each color class at most once.
\end{lemma}
\begin{proof}
	Since no forward arc skips a layer, \(P\) visits every layer.
	It visits exactly one vertex of each \(G_h\), as the two vertices are mates.
	Suppose \(P\) uses a backward arc between layers.
	It cannot return to \(q\).
	If the arc starts in \(G_h\), then \(P\) must visit \(G_h\) again to reach \(r\).
	If it starts in \(X_h\), then \(h>1\) and \(P\) has already visited \(G_{h-1}\).
	The arc either ends in \(G_{h-1}\) or lands in an earlier layer, forcing another visit to \(G_{h-1}\) on the way to \(r\).
	Both cases contradict the upper bound on the number of visited vertices per color class.
	
	Every forward arc between two internal layers preserves the superscript.
	Thus, \(P\) can switch tracks only within an \(X_h\), and only from \(T\) to \(F\).
	If the first condition fails, then \(P\) misses \(u_h^T\) at some negative occurrence and must visit \(u_h^F\) there.
	Since all positive occurrences come later, \(P\) visits \(u_h^F\) at every positive occurrence.
	If one sign is absent, the condition for that sign holds vacuously.
	
	Following a single track visits exactly one vertex of every layer.
\end{proof}

\subsection{The clause gadget}
The clause gadget has vertices \(q,r,p_1,p_2,p_3\).
The arcs are given by \(q\to\{p_1,p_2,p_3\}\to r\to q\) and \(p_i\to p_j\) for \(i<j\).
As the only out-neighbors of \(q\) are the ports, every traversal visits at least one port.
For each \(i\in\{1,2,3\}\), the traversal \(qp_ir\) visits only that port.
The gadget is visualized in~\cref{fig:gadgets}.

\subsection{Correctness}
Given a satisfying assignment, follow the \(T\)-track for true variables and the \(F\)-track for false variables.
These traversals visit the mate of a port if and only if the corresponding literal is false.
In each clause, choose a true literal and visit only its port between \(q\) and \(r\).
Since the mate of every chosen port is absent, concatenating the traversals by \cref{lem:order} gives a path intersecting each color class at most once.

Conversely, decompose any feasible path by \cref{lem:order}.
Set \(x_i\) to true if its traversal visits \(u_h^T\) at every negative occurrence, and to false otherwise.
By \cref{lem:tracks}, the path visits the mate of every port corresponding to a false literal.
In each clause gadget, choose a port visited by the path.
Its mate is absent, so the corresponding literal is true.
Thus, the assignment satisfies \(\varphi\).

\section{Proof of Theorem \ref{thm:main}}
In both constructions, exactly one arc joins each pair of vertices in different color classes, and no arc joins mates.
Thus, the constructed digraphs are multipartite tournaments of independence number two, since \(m\geq1\) and each port has a mate.

In either construction, while there is a singleton color class \(\{v\}\), add a private mate \(d_v\) of \(v\) and add arcs from \(d_v\) to every other vertex except for \(v\).
The vertex \(d_v\) is not reachable from \(s\) and so does not affect the previous construction.
After padding, all color classes have size exactly two.

Before padding, the construction in \cref{sec:cover} has \(4n+3m\) vertices in the variable gadgets and \(8m\) in the clause gadgets, for a total of \(4n+11m\) vertices.
In \cref{sec:optional}, a variable with \(d\) occurrences contributes \({2+2d+2(d-1)=4d}\) vertices.
The \(3m\) occurrences and the \(m\) clause gadgets therefore give \(12m+5m=17m\) vertices in total.
Padding at most doubles the order, so the constructions take \({\Oh((n+m)^2)}\) time.

All three problems belong to \(\NP\) by the witness characterization, since we can check the endpoints, distinctness, successive arcs and color class counts of a proposed vertex sequence in polynomial time.

\section*{Declaration of generative AI and AI-assisted technologies in the manuscript preparation process}
During the preparation of this work, the author used GPT-6.3 Astra by OpenAI in order to improve the presentation of the initial draft of the article.
After using this tool, the author reviewed and edited the content as needed and takes full responsibility for the content of the published article.

\bibliographystyle{elsarticle-num}
\bibliography{qhp}
\end{document}